\documentclass[12pt,reqno]{amsart}
\usepackage[a4paper,margin=28mm]{geometry}
\usepackage{amsmath,amssymb,amsthm,mathtools}
\numberwithin{equation}{section}
\usepackage[T1]{fontenc}
\usepackage{lmodern}
\ifdefined\XeTeXversion\else
  \usepackage{microtype}
\fi
\usepackage{enumerate}
\usepackage{xcolor}
\usepackage[colorlinks,linkcolor=blue,citecolor=blue,urlcolor=blue]{hyperref}
\hypersetup{
  pdftitle={Spectrality and Beurling dimensions of self-similar measures with two consecutive digit blocks},
  pdfauthor={Jing-cheng Liu, Jia-jie Wang and Yun-fang Yi}
}
\renewcommand{\andify}{\nxandlist{\unskip, }{\unskip{} and~}{\unskip{} and~}}
\makeatletter
\let\author@andify\andify
\makeatother

\makeatletter
\@namedef{subjclassname@2020}{\textup{2020} Mathematics Subject Classification}
\makeatother

\newtheorem{theorem}{Theorem}[section]
\newtheorem{proposition}[theorem]{Proposition}
\newtheorem{lemma}[theorem]{Lemma}

\theoremstyle{definition}
\newtheorem{definition}[theorem]{Definition}
\theoremstyle{remark}

\newcommand{\Z}{\mathbb Z}
\newcommand{\N}{\mathbb N}
\newcommand{\R}{\mathbb R}
\newcommand{\cZ}{\mathcal Z}
\newcommand{\bigast}{\mathop{\ast}}

\DeclareMathOperator{\supp}{supp}

\title[Spectrality and Beurling dimensions of self-similar measures]{%
  Spectrality and Beurling dimensions of self-similar measures
  with two consecutive digit blocks}
\author{Jing-cheng Liu}
\address{Key Laboratory of Computing and Stochastic Mathematics
(Ministry of Education), School of Mathematics and Statistics,
Hunan Normal University, Changsha, Hunan 410081, P.R. China.}
\email{jcliu@hunnu.edu.cn}
\author[Jia-jie Wang]{Jia-jie Wang\textsuperscript{*}}
\address{Key Laboratory of Computing and Stochastic Mathematics
(Ministry of Education), School of Mathematics and Statistics,
Hunan Normal University, Changsha, Hunan 410081, P.R. China.}
\email{wjj2021hnsd@163.com}
\author{Yun-fang Yi}
\address{Key Laboratory of Computing and Stochastic Mathematics
(Ministry of Education), School of Mathematics and Statistics,
Hunan Normal University, Changsha, Hunan 410081, P.R. China.}
\email{1024799953@qq.com}
\date{\today}


\thanks{The research is supported  by the Hunan Provincial Natural Science Foundation, Grant No.2024JJ3023.\\
*Corresponding author}

\begin{document}
\begin{abstract}
Let $0<\rho<1$ and let $D=m_1D_{N_1}\oplus m_2D_{N_2}$, where
$N_1,N_2\ge2$ and $m_1,m_2$ are positive
integers, and $D_N=\{0,1,\ldots,N-1\}$ for positive integer $N$. Let $\mu_{\rho,D}$ be the self-similar probability
measure generated by the maps $\phi_a(x)=\rho(x+a)$ for $a\in D$.
We characterize spectrality by an explicit divisibility
condition on $m_1,m_2,N_1,N_2$ and $p=\rho^{-1}$. In particular,
spectrality requires $p$ to be an integer multiple of $q=N_1N_2$.
If $p=q$, then $\mu_{\rho,D}$ is spectral if and only if its support
tiles $\R$ by translations. Under these equivalent conditions,
$\mu_{\rho,D}$ is normalized Lebesgue measure on its support and every
spectrum has Beurling dimension one. If $\mu_{\rho,D}$ is spectral and
$p>q$, then the possible Beurling dimensions of its spectra form the interval
$[0,\log q/\log p]$. Each value in this interval is attained by
continuum many spectra contained in a common countable subset of $\R$.
\end{abstract}

\maketitle

\section{Introduction}
A compactly supported Borel probability measure $\mu$ on $\R$ is
called a spectral measure if $L^2(\mu)$ has an orthonormal basis
of the form
\[
E_\Lambda=(e_\lambda)_{\lambda\in\Lambda},\qquad
e_\lambda(x)=e^{2\pi i\lambda x},
\]
where $\Lambda$ is a countable subset of $\R$. We call $\Lambda$
a spectrum of $\mu$. More generally, $\Lambda$ is an orthogonal set
for $\mu$ if $\langle e_\lambda,e_{\lambda'}\rangle_{L^2(\mu)}=0$
for all distinct $\lambda,\lambda'\in\Lambda$.
A compact set $T\subset\R$ of positive Lebesgue measure $|T|$ is
called a spectral set if $|T|^{-1}\mathbf 1_T\,dx$ is a spectral
measure. For example, $[0,1]$ has spectrum $\Z$ and tiles $\R$ by
integer translations. In dimension one, Fuglede's conjecture
\cite{Fug74} states that $T$ is a spectral set if and only if $T$
tiles $\R$ by translations.

\medskip
Jorgensen and Pedersen \cite{JP98} proved that the Cantor measure
with contraction ratio $1/4$ and digits $0$ and $2$ is spectral.
This singular measure and Lebesgue measure on $[0,1]$ are both
self-similar. For $0<\rho<1$ and a nonempty finite set $D\subset\R$,
consider the maps $\phi_a(x)=\rho(x+a)$, $a\in D$. The self-similar
measure $\mu_{\rho,D}$ is the unique Borel probability measure
satisfying
\[
\mu_{\rho,D}=\frac{1}{\#D}\sum_{a\in D}(\phi_a)_\#\mu_{\rho,D},
\]
where $(\phi_a)_\#\mu_{\rho,D}$ denotes the pushforward of
$\mu_{\rho,D}$ under $\phi_a$. The support $T(\rho,D)$ is the
unique nonempty compact set satisfying
$T(\rho,D)=\bigcup_{a\in D}\phi_a(T(\rho,D))$.

\medskip
Write $p=\rho^{-1}$ and $D_N=\{0,1,\ldots,N-1\}$ for $N\ge1$.
For $N\ge2$, Dai, He and Lau \cite{DHL14} proved that
$\mu_{\rho,D_N}$ is spectral if and only if $p$ is an integer
multiple of $N$. In this case $(p,D_N,(p/N)D_N)$ is a Hadamard
triple. More generally, \L{}aba and Wang \cite{LW02} proved that
$\mu_{p^{-1},D}$ is spectral whenever $(p,D,L)$ is an integer
Hadamard triple. Dutkay, Haussermann and Lai \cite{DHL19} proved
the corresponding result for self-affine measures in higher
dimensions.

\medskip
For a fixed pair $(p,D)$, spectrality of $\mu_{p^{-1},D}$ does
not imply the existence of such a set $L$. Take $p=4$ and
$D=\{0,1,8,9\}$. Lagarias and Wang \cite{LW96I} showed that
$T(1/4,D)=[0,1]\cup[2,3]$. Dutkay and Jorgensen \cite{DJ09}
observed that $\mu_{1/4,D}$ is normalized Lebesgue measure on this
set and has spectrum $\Z+\{0,1/4\}$. Since $0\equiv8\pmod4$, the
rows indexed by $0$ and $8$ in
$(e^{2\pi i a\ell/4})_{a\in D,\,\ell\in L}$ coincide for every
$L\subset\Z$. Thus no $L\subset\Z$ makes $(4,D,L)$ a Hadamard triple.

\medskip
The digit set in this example has the form $D_2\oplus8D_2$, where
$\oplus$ denotes a sum with unique representations. Liu, Peng and
Wu \cite{LPW19} considered $D=D_N\oplus N^aD_N$ and $p=N^b$ for
integers $N\ge2$ and $a,b\ge1$. They proved that $\mu_{\rho,D}$
is spectral if and only if $b\nmid a$. An and Wang \cite{AW21}
characterized spectrality for strict product-form digit sets with
respect to $r_1r_2$, where $r_1$ and $r_2$ are primes.
In \cite{LWZ26} we characterized spectrality for
$D=D_{N_1}\oplus mD_{N_2}$ with integers $N_1,N_2\ge2$ and $m\ge N_1$.

\medskip
Every digit in a positive dilate of $D_{N_1}\oplus mD_{N_2}$
is an integer multiple of the least positive digit. If we replace
$D_2$ by $3D_2$ in $D_2\oplus8D_2$, we obtain
\[
3D_2\oplus8D_2=\{0,3,8,11\}.
\]
Since $3\nmid8$, no dilation reduces this example to the case
treated in \cite{LWZ26}. Su, Wu and Chen \cite{SWC22} covered
this example in their study of sums of the form
$\bigoplus_{j=0}^k N^{a_j}h_jD_N$, where $N$ is prime,
the $a_j$ and $h_j$ are integers, $0\le a_0<\cdots<a_k$ and
$\gcd(h_j,N)=1$ for all $j$.

\medskip
We now allow the two progressions to have different lengths and
arbitrary positive integer common differences. We consider
\begin{equation}\label{eq:digits}
D=m_1D_{N_1}\oplus m_2D_{N_2},
\qquad N_1,N_2\ge2,\quad m_1,m_2\in\N^*.
\end{equation}
We write $\N^*$ for the positive integers and $q=\#D=N_1N_2$.
Dividing all digits by $\gcd(m_1,m_2)$ only dilates the measure.
Thus we may assume
\begin{equation}\label{eq:normalization}
\gcd(m_1,m_2)=1.
\end{equation}
If $m_1=1$, the direct sum in \eqref{eq:digits} forces $m_2\ge N_1$.
If $m_2=1$, we interchange the two progressions.

\begin{theorem}\label{thm:main}
Let $0<\rho<1$ and suppose that $D$ satisfies \eqref{eq:digits} and
\eqref{eq:normalization}. Then $\mu_{\rho,D}$ is spectral if and only
if $p=\rho^{-1}$ is an integer multiple of $q$ and
\begin{equation}\label{eq:criterion}
N_1\mid\frac{m_2}{\gcd(m_2,p^{d_2})}
\quad\text{or}\quad
N_2\mid\frac{m_1}{\gcd(m_1,p^{d_1})},
\end{equation}
where
\[
d_i=\max\left\{j\in\Z_{\ge0}:
\gcd\left(\frac{m_iN_i}{\gcd(m_iN_i,p^j)},N_i\right)>1\right\},
\qquad i\in\{1,2\}.
\]
\end{theorem}

\medskip
If $m_1=1$, the second alternative in \eqref{eq:criterion} is
impossible. In this case the conditions in \cite{LWZ26} are
\[
N_1\mid p,\qquad N_2\mid p,\qquad
N_1\mid\frac{m_2}{\gcd(m_2,p^d)}.
\]
By Lemma~\ref{lem:productdiv}, these conditions imply $N_1N_2\mid p$
even when $N_1$ and $N_2$ have a common prime factor. Thus
Theorem~\ref{thm:main} recovers the criterion in \cite{LWZ26}.

\medskip
To prove necessity, we first show that spectrality forces $p$
to be an integer divisible by both $N_1$ and $N_2$. We then compare
the two sets of zeros of $\widehat\mu_{\rho,D}$ contributed by the
two progressions. The zeros from the $i$-th progression are
$p^ja/(m_iN_i)$ with $j\ge1$ and $a\in\Z\setminus N_i\Z$.
Suppose that both alternatives in \eqref{eq:criterion} fail.
For $i=1,2$, we select a nontrivial finite convolution factor at
level $d_i+1$ of the $i$-th progression. Given an orthogonal set
$\Lambda$ for $\mu_{\rho,D}$ with $0\in\Lambda$, we can remove one
of these factors so that the Fourier transform of the remaining
convolution still vanishes on $\Lambda\setminus\{0\}$.
Lemma~\ref{lem:obstruction} then shows that $\Lambda$ cannot be
a spectrum of $\mu_{\rho,D}$.

\medskip
Conversely, suppose that $q\mid p$ and the first alternative in
\eqref{eq:criterion} holds. After a suitable dilation, we separate the
first $d$ convolution factors arising from $m_2D_{N_2}$. We then
combine the factor at level $j+d$ from $m_2D_{N_2}$ with the
factor at level $j$ from $m_1D_{N_1}$ for each $j\ge1$.
For example, take $p=4$ and
$D=3D_2\oplus8D_2$. Then $d=1$. Since $8/4=2$ and
$8/4^{j+1}=2/4^j$ for $j\ge1$, we obtain
\[
\mu_{1/4,D}=\frac{\delta_0+\delta_2}{2}*\mu_{1/4,B},
\qquad B=3D_2\oplus2D_2=\{0,2,3,5\}.
\]
The digits in $B$ form a complete set of residues modulo $4$.
Thus $(4,B,D_4)$ is a Hadamard triple. Since $\gcd(B-B)=1$,
Theorem~\ref{thm:intspectrum} gives a spectrum $\Gamma\subset\Z$
of $\mu_{1/4,B}$. The first factor has spectrum $\{0,1/4\}$.
By Lemma~\ref{lem:combine}, $\{0,1/4\}+\Gamma$ is a spectrum of
$\mu_{1/4,D}$.

\medskip
We next consider the case $p=q$. A compact set $T\subset\R$ is a
translation tile if $0<|T|<\infty$ and there exists a discrete set
$\Gamma\subset\R$ such that
$\sum_{\gamma\in\Gamma}\mathbf 1_T(x-\gamma)=1$ for almost every
$x\in\R$. For $D\subset\Z$ with $\#D=p$, the results of Kenyon
\cite{Kenyon92} and Lagarias and Wang \cite{LW96I} give
\[
|T(p^{-1},D)|>0
\quad\Longleftrightarrow\quad
\widehat\mu_{p^{-1},D}(k)=0\quad(k\in\Z\setminus\{0\}).
\]
By \cite{LW96}, $T(p^{-1},D)$ has positive measure if and only
if $T(p^{-1},D)$ is a translation tile. In \cite{LWZ26} we proved
that for $D=D_{N_1}\oplus mD_{N_2}$ the support is a spectral set
if and only if it is a translation tile. For the digit sets in
\eqref{eq:digits}, we relate tiling of the support to spectrality
of the measure.

\begin{theorem}\label{thm:tilemain}
Let $p=q$ and suppose that $D$ satisfies \eqref{eq:digits} and
\eqref{eq:normalization}. Then the following statements are equivalent.
\begin{enumerate}[\rm(i)]
\item $T(p^{-1},D)$ is a translation tile.
\item $\mu_{p^{-1},D}$ is spectral.
\item The divisibility condition \eqref{eq:criterion} holds.
\end{enumerate}
\end{theorem}

\medskip
Write $T=T(p^{-1},D)$. Under the equivalent conditions of
Theorem~\ref{thm:tilemain}, $\mu_{p^{-1},D}=|T|^{-1}\mathbf 1_T\,dx$.
Thus $T$ is a spectral set. If $p>q$, the identity
$T=\bigcup_{a\in D}p^{-1}(T+a)$ gives $|T|\le(q/p)|T|$.
Hence $|T|=0$ and $\mu_{p^{-1},D}$ is singular.

\medskip
We compare the two cases by counting the elements of a spectrum
in intervals of length $2R$. For a locally finite set
$\Lambda\subset\R$ and $R>0$, write
$M_\Lambda(R)=\sup_{x\in\R}\#(\Lambda\cap[x-R,x+R])$.
The upper Beurling dimension of $\Lambda$ is
\begin{equation}\label{eq:be-definition}
\dim_{\mathrm{Be}}\Lambda
=\inf\left\{u>0:
\limsup_{R\to\infty}\frac{M_\Lambda(R)}{R^u}=0\right\}.
\end{equation}
Suppose that $\mu_{p^{-1},D}$ is spectral. If $p=q$, Landau's
density theorem \cite{Landau67} gives $M_\Lambda(R)\ge |T|R$ for
every spectrum $\Lambda$ and all sufficiently large $R$. If $p>q$,
we construct spectra $\Lambda$ for which $M_\Lambda(R)=O(\log R)$
as $R\to\infty$.

\medskip
For a spectral measure $\mu$, write
$\mathcal B(\mu)=\{\dim_{\mathrm{Be}}\Lambda:
\Lambda\text{ is a spectrum of }\mu\}$.
Let $s=\log q/\log p$. For an integer Hadamard triple $(p,B,L)$
with $2\le\#B=q<p$, Lu~\cite{Lu26} proved that
$\mu_{p^{-1},B}$ has continuum many spectra of each Beurling
dimension in $[0,s]$. The same conclusion holds for product-form Hadamard triples
by the results of Yang and Wang~\cite{YW26} and Li and
Zhou~\cite{LZ26}. For $0<t<s$, Li and Zhou also showed that the
upper $t$-Beurling density can be prescribed.

\begin{theorem}\label{thm:be-range}
Suppose that $D$ satisfies \eqref{eq:digits} and
\eqref{eq:normalization} and that $\mu=\mu_{p^{-1},D}$ is spectral. Then
\begin{equation}\label{eq:be-full-range}
\mathcal B(\mu)=
\begin{cases}
\{1\},&p=q,\\
[0,s],&p>q.
\end{cases}
\end{equation}
If $p>q$, then there is a countable $\mathcal G\subset\R$ such that
for each $t\in[0,s]$, continuum many spectra of $\mu$ of dimension
$t$ are contained in $\mathcal G$.
\end{theorem}

\medskip
Suppose that $p>q$ and $\mu_{p^{-1},D}$ is spectral. After
interchanging the two progressions if necessary, we obtain
$QD=cD_{N_1}\oplus p^dMD_{N_2}$ in
Proposition~\ref{prop:sufficient}. With the notation of that proof,
take $L_1=(p/N_1)D_{N_1}$ and $L_2=(p/(uN_2))D_{N_2}$.
Then $(p,QD,L_1\oplus L_2)$ is a Hadamard triple if $d=0$ and
a product-form Hadamard triple in the sense of An and Lai~\cite{AL23}
if $d\ge1$. Since dilation preserves Beurling dimension, the above
results also give continuum many spectra of $\mu_{p^{-1},D}$ of
each dimension in $[0,s]$.

\medskip
We give a direct construction using the decomposition
$\mu_{p^{-1},QD}=\delta_A*\nu$ in Proposition~\ref{prop:sufficient}.
The measure $\delta_A$ is uniform on a finite set $A\subset\Z$
and $\nu$ is generated by an integer Hadamard triple. Fix a spectrum
$F$ of $\delta_A$ with $0\in F$. For each $t\in[0,s]$ we construct
continuum many integer spectra $\Gamma$ of $\nu$ with
$\dim_{\mathrm{Be}}\Gamma=t$. Then $Q(F+\Gamma)$ is a spectrum
of $\mu_{p^{-1},D}$ of the same dimension. Since $A\subset\Z$,
orthogonality gives $F\cap\Z=\{0\}$. Hence $(F+\Gamma)\cap\Z=\Gamma$.
Distinct choices of $\Gamma$ yield distinct spectra and we can
take $\mathcal G=Q(F+\Z)$ for all $t$.

\medskip
For $D=3D_2\oplus8D_2$ and $p=2^b$ with an integer $b\ge2$, we have
$d=\lfloor3/b\rfloor$ and $8/\gcd(8,p^d)=2^{3-bd}$.
Since $2\nmid3$, Theorem~\ref{thm:main} gives spectrality if and
only if $b\nmid3$. This also follows from \cite{SWC22} with
$N=2$, $(a_0,a_1)=(0,3)$ and $(h_0,h_1)=(3,1)$. In particular,
$\mu_{1/8,D}$ is not spectral. For $p=4$ and $p=16$,
Theorem~\ref{thm:be-range} gives
\[
\mathcal B(\mu_{1/4,D})=\{1\},\qquad
\mathcal B(\mu_{1/16,D})=[0,1/2].
\]

\medskip
The rest of the paper is organized as follows.
In Section~\ref{se2} we describe the zeros of $\widehat\mu_{\rho,D}$
and recall the Fourier criteria for spectrality and tiling.
In Section~\ref{sec:spectrality-tiling} we prove the spectrality
criterion in Theorem~\ref{thm:main}. We then show that for $p=q$
the same divisibility condition characterizes tiling by
$T(p^{-1},D)$ (Theorem~\ref{thm:tilemain}).
In Section~\ref{sec:beurling} we first obtain an upper bound for
the Beurling dimension of an orthogonal set. We then use the
convolution decomposition from Section~\ref{sec:spectrality-tiling}
to construct spectra of prescribed dimension and complete the
proof of Theorem~\ref{thm:be-range}.

\section{Preliminaries}\label{se2}
For a compactly supported Borel probability measure $\mu$ on $\R$, we write
$\widehat\mu(\xi)=\int e^{2\pi i\xi x}\,d\mu(x)$. For a nonempty finite
subset $B$ of $\R$, let $\delta_B=(\#B)^{-1}\sum_{b\in B}\delta_b$, where
$\delta_b$ is the point mass at $b$. The mask of $B$ is
$m_B(\xi)=\widehat{\delta_B}(\xi)=(\#B)^{-1}\sum_{b\in B}e^{2\pi i b\xi}$.
If $A\oplus B$ is a direct sum, then $\delta_{A\oplus B}=\delta_A*\delta_B$.

\medskip
The random series $\sum_{j\ge1}\rho^j b_j$, with independent digits $b_j$
uniformly distributed on $B$, converges absolutely because $B$ is bounded.
Its distribution satisfies the defining measure equation for $\mu_{\rho,B}$.
Thus $\mu_{\rho,B}=\bigast_{j\ge1}\delta_{\rho^jB}$, where the infinite
convolution is the weak limit of the finite convolutions. Iterating the
measure equation in Fourier form gives
\[
\widehat\mu_{\rho,B}(\xi)=\left(\prod_{j=1}^n m_B(\rho^j\xi)\right)
\widehat\mu_{\rho,B}(\rho^n\xi).
\]
The last factor tends to $1$ as $n\to\infty$. Hence the Fourier transform is
the infinite product of the masks. If $\widehat\mu_{\rho,B}(\xi)=0$, then
for all sufficiently large $n$ the last factor is nonzero. The finite
product must then contain a zero factor. Conversely, a zero mask factor
makes $\widehat\mu_{\rho,B}(\xi)=0$.

\medskip
We write $\cZ(f)=\{\xi\in\R:f(\xi)=0\}$ for a function on $\R$.
The sum defining $m_{D_N}$ is geometric. It equals $1$ at integers
and vanishes at the nonintegral multiples of $1/N$. These are all its
zeros. For $D$ as in \eqref{eq:digits}, directness gives
$m_D(\xi)=m_{D_{N_1}}(m_1\xi)m_{D_{N_2}}(m_2\xi)$. Therefore
\begin{equation}\label{eq:zeros}
\cZ(\widehat\mu_{\rho,D})
=\bigcup_{i=1}^{2}\bigcup_{j\ge1}
\frac{\rho^{-j}}{m_iN_i}(\Z\setminus N_i\Z).
\end{equation}

\medskip
Since $\mu$ has mass $1$, each $e_\lambda$ has norm $1$. The inner product
$\langle e_\lambda,e_{\lambda'}\rangle_{L^2(\mu)}$
equals $\widehat\mu(\lambda-\lambda')$. Thus orthogonality is equivalent to
\begin{equation}\label{2.3}
(\Lambda-\Lambda)\setminus\{0\}\subseteq\cZ(\widehat\mu).
\end{equation}
Multiplication by $e_t$ is unitary on $L^2(\mu)$ and sends $E_\Lambda$
to $E_{\Lambda+t}$. We may therefore translate a nonempty $\Lambda$ to
contain $0$ while preserving orthogonality and completeness.

\begin{theorem}[\cite{JP98,DHL14}]\label{2.15}
Let $\mu$ be a compactly supported Borel probability measure on $\R$
and let $\Lambda\subset\R$ be countable. Write
$Q_{\mu,\Lambda}(\xi)=\sum_{\lambda\in\Lambda}
|\widehat\mu(\xi+\lambda)|^2$.
\begin{enumerate}[\rm(i)]
\item $E_\Lambda$ is orthonormal in $L^2(\mu)$ if and only if
$Q_{\mu,\Lambda}(\xi)\le1$ for every $\xi\in\R$.
\item $\Lambda$ is a spectrum of $\mu$ if and only if
$Q_{\mu,\Lambda}(\xi)=1$ for every $\xi\in\R$.
\end{enumerate}
\end{theorem}

The following lemma uses the zeros at $\Lambda\setminus\{0\}$ to
test completeness after finite convolution. Compare
\cite[Lemma~2.2]{DHL14}.
\begin{lemma}\label{lem:obstruction}
Let $\eta$ and $\nu$ be compactly supported probability measures and suppose
that $\eta$ has finite support containing at least two points. If
$\Lambda\setminus\{0\}\subseteq\cZ(\widehat\nu)$, then $\Lambda$ cannot be a
spectrum of $\eta*\nu$.
\end{lemma}

\begin{proof}
Write $\mu=\eta*\nu$ and choose distinct atoms $a,b$ of $\eta$.
For $c\in\{a,b\}$, let $\nu_c=\delta_c*\nu$. The positive mass of $\eta$
at $c$ gives $\eta(\{c\})\nu_c\le\mu$, so the density
$h_c=d\nu_c/d\mu$ is bounded by $1/\eta(\{c\})$. To find a function
orthogonal to $E_\Lambda$, consider $f=h_a-h_b$ in $L^2(\mu)$. Then
\[
\langle f,e_\lambda\rangle_{L^2(\mu)}
=\widehat\nu_a(-\lambda)-\widehat\nu_b(-\lambda)
=\bigl(e^{-2\pi i a\lambda}-e^{-2\pi i b\lambda}\bigr)
\widehat\nu(-\lambda).
\]
If $\lambda=0$, then the difference of the phases vanishes. If
$\lambda\in\Lambda\setminus\{0\}$, then
$\widehat\nu(-\lambda)=\overline{\widehat\nu(\lambda)}=0$.
On the other hand, the first moments of the two translated measures differ
by $a-b$. Thus $\int x f(x)\,d\mu(x)=a-b\ne0$ and $f$ is nonzero.
It follows that $E_\Lambda$ is incomplete in $L^2(\mu)$.
\end{proof}

\begin{theorem}[{\cite[Theorem~1.3]{AW21}}]\label{thm:integer}
Let $0<\rho<1$ and let $A\subset\R$ be finite with at least two elements.
If $\cZ(m_A)\subseteq\alpha\Z$ for some nonzero $\alpha\in\R$ and
$\mu_{\rho,A}$ is spectral, then $\rho^{-1}$ is an integer.
\end{theorem}

\begin{definition}
Let $p\ge2$ be an integer. Let $B,L\subset\Z$ be nonempty and finite with
$\#B=\#L$. The triple $(p,B,L)$ is a Hadamard triple if the matrix
\[
\frac1{\sqrt{\#B}}\left(e^{2\pi i b\ell/p}\right)_{b\in B,\,\ell\in L}
\]
is unitary. Equivalently, $m_B((\ell-\ell')/p)=0$ for every pair of
distinct $\ell,\ell'\in L$. The pair $(p,B)$ is admissible if such an $L$ exists.
\end{definition}

\begin{theorem}\label{thm:intspectrum}
If $(p,B)$ is an admissible pair with $\gcd(B-B)=1$, then
$\mu_{p^{-1},B}$ has a spectrum contained in $\Z$.
\end{theorem}

\begin{proof}
Choose $b_0\in B$ and let $B_0=B-b_0$. Translating $B$ multiplies each
mask value by a phase, so $(p,B_0)$ is admissible. Since $0\in B_0$ and
$\gcd(B_0)=\gcd(B-B)=1$, we apply \cite[Theorem~5.4]{DHL19} to obtain an
integer spectrum for $\mu_{p^{-1},B_0}$. The random-series representation
shows that $\mu_{p^{-1},B}$ is the translate of $\mu_{p^{-1},B_0}$ by
$b_0/(p-1)$. Translation of the measure preserves its spectra because
pullback by the translation sends each exponential to a constant phase
times the same exponential.
\end{proof}

\begin{theorem}[\cite{Kenyon92,LW96,LW96I}]\label{thm:tilecriterion}
Let $p\ge2$ be an integer and let $B\subset\Z$ have $\#B=p$. Then the
following statements are equivalent.
\begin{enumerate}[\rm(i)]
\item $T(p^{-1},B)$ has positive Lebesgue measure.
\item $T(p^{-1},B)$ is a translation tile.
\item $\Z\setminus\{0\}\subseteq\cZ(\widehat\mu_{p^{-1},B})$.
\end{enumerate}
In (iii), equivalently, for every $k\in\Z\setminus\{0\}$ there exists
$j\ge1$ such that $m_B(p^{-j}k)=0$.
\end{theorem}

\begin{lemma}\label{lem:combine}
Let $A\subset\R$ be nonempty and finite and let $L$ be a spectrum of
$\delta_A$. Suppose that a compactly supported probability measure $\nu$
has a spectrum $\Lambda$ satisfying $a\lambda\in\Z$ for every
$a\in A$ and $\lambda\in\Lambda$. Then $L+\Lambda$ is a spectrum of
$\delta_A*\nu$.
\end{lemma}

\begin{proof}
The integrality assumption gives $m_A(t+\lambda)=m_A(t)$ for every
$t\in\R$ and $\lambda\in\Lambda$. If $\ell+\lambda=\ell'+\lambda'$, then
$m_A(\ell-\ell')=m_A(\lambda'-\lambda)=1$. The orthogonality of $L$
forces $\ell=\ell'$ and then $\lambda=\lambda'$. Thus each element of
$L+\Lambda$ has a unique representation. We can now group the nonnegative
terms by $\ell$ and apply Theorem~\ref{2.15}(ii) to both factors. We obtain
\begin{align*}
Q_{\delta_A*\nu,L+\Lambda}(\xi)
&=\sum_{\ell\in L}|m_A(\xi+\ell)|^2
  \sum_{\lambda\in\Lambda}|\widehat\nu(\xi+\ell+\lambda)|^2\\
&=\sum_{\ell\in L}|m_A(\xi+\ell)|^2=1.
\end{align*}
By Theorem~\ref{2.15}(ii), $L+\Lambda$ is a spectrum of $\delta_A*\nu$.
\end{proof}

\section{Spectrality and tiling}\label{sec:spectrality-tiling}

We prove Theorem~\ref{thm:main} and use the convolution decomposition
to establish Theorem~\ref{thm:tilemain}.

\subsection{Spectrality}
We first prove that spectrality forces each block size to divide $p$.
The proof removes one finite convolution factor whose Fourier zeros already
occur in the remaining factors. This adapts the argument in
\cite[Proposition~3.1]{LWZ26} to either scaled block.

\begin{proposition}\label{prop:individual}
If $\mu_{\rho,D}$ is spectral, then $p=\rho^{-1}$ is an integer divisible
by both $N_1$ and $N_2$.
\end{proposition}

\begin{proof}
The mask factorization in Section~\ref{se2} gives
$\cZ(m_D)\subseteq(m_1m_2N_1N_2)^{-1}\Z$. By Theorem~\ref{thm:integer},
$p$ is an integer. Fix $i\in\{1,2\}$ and suppose that $N_i\nmid p$.
Write $g=\gcd(N_i,p)$, $n=N_i/g$ and $u=p/g$. Then $n\ge2$ and
$\gcd(n,u)=1$. The identity $D_{N_i}=D_g\oplus gD_n$ allows us to remove
$\eta=\delta_{p^{-2}m_i gD_n}$ from the second-level factor. Write $\nu$ for
the convolution of all remaining factors, so that $\mu_{p^{-1},D}=\eta*\nu$.
In particular, $\delta_{p^{-1}m_iD_{N_i}}$ remains a factor of $\nu$.

\medskip
For $a\in\Z\setminus n\Z$, the divisibility $N_i\mid pa$ would imply
$n\mid ua$ and hence $n\mid a$. Since $n\nmid a$, we have $N_i\nmid pa$.
Using the mask zeros of $D_n$ and $D_{N_i}$, we obtain
\begin{align*}
\cZ(\widehat\eta)
&=\frac{p^2}{m_iN_i}(\Z\setminus n\Z)\\
&\subseteq\frac{p}{m_iN_i}(\Z\setminus N_i\Z)
=\cZ(\widehat{\delta_{p^{-1}m_iD_{N_i}}})
\subseteq\cZ(\widehat\nu).
\end{align*}
Since $\widehat\mu_{p^{-1},D}=\widehat\eta\,\widehat\nu$, the zeros of
$\widehat\mu_{p^{-1},D}$ equal those of $\widehat\nu$. A spectrum
$\Lambda$ containing $0$ would satisfy
$\Lambda\setminus\{0\}\subseteq\cZ(\widehat\nu)$ by \eqref{2.3}.
Since $n\ge2$, this contradicts Lemma~\ref{lem:obstruction}.
\end{proof}

For the rest of the necessity argument, assume that $p$ is an integer
divisible by both $N_1$ and $N_2$. For a prime $L$
and a nonzero integer $a$, write
$v_L(a)=\max\{k\in\Z_{\ge0}:L^k\mid a\}$.
The condition in the definition of $d_i$ holds at $j$ if and only if
some prime $L\mid N_i$ satisfies
$v_L(m_iN_i)-jv_L(p)>0$. Since $v_L(p)>0$ for those primes and
$j=0$ satisfies the condition, both maxima are finite and nonnegative.
Taking the largest permissible $j$ gives
\begin{align}
d_1&=\max_{\substack{L\mid N_1\\L\ \mathrm{prime}}}
\left\lfloor\frac{v_L(m_1N_1)-1}{v_L(p)}\right\rfloor.\label{eq:dp}\\
d_2&=\max_{\substack{L\mid N_2\\L\ \mathrm{prime}}}
\left\lfloor\frac{v_L(m_2N_2)-1}{v_L(p)}\right\rfloor,\label{eq:d}
\end{align}
To express the cancellation of common prime powers, we write
\begin{equation}\label{eq:reduced}
\widetilde m_i=\frac{m_i}{\gcd(m_i,p^{d_i})},\quad
\widetilde p_i=\frac{p^{d_i}}{\gcd(m_i,p^{d_i})}
\quad(i=1,2).
\end{equation}
For each $i$, the two integers in \eqref{eq:reduced} are coprime.
Condition \eqref{eq:criterion} is equivalent to
$N_1\mid\widetilde m_2$ or $N_2\mid\widetilde m_1$. For every prime $L$,
\begin{equation}\label{eq:reduced-valuation}
v_L(\widetilde m_i)=\max\{v_L(m_i)-d_i v_L(p),0\}.
\end{equation}
If $L\mid N_i$, then the formula for $d_i$ gives
$v_L(m_iN_i)\le(d_i+1)v_L(p)$. If $v_L(m_i)\ge d_i v_L(p)$,
we subtract $d_i v_L(p)$ and use \eqref{eq:reduced-valuation}. If
$v_L(m_i)<d_i v_L(p)$, then $v_L(\widetilde m_i)=0$ and we use $N_i\mid p$.
In both cases,
\begin{equation}\label{eq:cancellation-bound}
v_L(\widetilde m_iN_i)\le v_L(p)\quad(L\mid N_i).
\end{equation}

\begin{lemma}\label{lem:primes}
Suppose that \eqref{eq:criterion} fails. For each $i\in\{1,2\}$, with
$k=3-i$, there is a prime $r_i\mid N_i$ such that
\begin{equation}\label{eq:prime-separation}
d_i v_{r_i}(p)+v_{r_i}(m_k)<d_k v_{r_i}(p)+v_{r_i}(m_iN_i).
\end{equation}
\end{lemma}

\begin{proof}
Fix $i$ and write $k=3-i$. If $d_i=0$, then $N_i\nmid\widetilde m_k$
allows us to choose a prime $r_i\mid N_i$ with
$v_{r_i}(\widetilde m_k)<v_{r_i}(N_i)$. By \eqref{eq:reduced-valuation},
\[
v_{r_i}(m_k)-d_k v_{r_i}(p)
\le v_{r_i}(\widetilde m_k)<v_{r_i}(N_i)\le v_{r_i}(m_iN_i).
\]
This is \eqref{eq:prime-separation} when $d_i=0$.

\medskip
If $d_i>0$, choose $r_i\mid N_i$ attaining the maximum in the formula
for $d_i$. Then $v_{r_i}(m_iN_i)>d_i v_{r_i}(p)\ge v_{r_i}(N_i)$.
Thus $r_i\mid m_i$ and \eqref{eq:normalization} gives $v_{r_i}(m_k)=0$.
The same strict inequality yields \eqref{eq:prime-separation}.
\end{proof}

To prepare the separation argument under failure of
\eqref{eq:criterion}, we fix the primes from Lemma~\ref{lem:primes}.
For each $i$, write $h_i=N_i/r_i$.
To distinguish the zeros that disappear after removing one convolution
factor, we use $D_{N_i}=D_{h_i}\oplus h_iD_{r_i}$ at level $d_i+1$.
Let $\eta_i=\delta_{p^{-(d_i+1)}m_i h_iD_{r_i}}$ and let $\nu_i$ be the
convolution of all remaining factors. Then $\mu_{p^{-1},D}=\eta_i*\nu_i$.
Write $R_i=\cZ(\widehat\eta_i)$ and $Z_i=\cZ(\widehat\nu_i)$. The mask
formula gives $R_i=p^{d_i+1}(\Z\setminus r_i\Z)/(m_iN_i)$ and
\begin{equation}\label{eq:union}
\cZ(\widehat\mu_{p^{-1},D})=R_i\cup Z_i\quad(i=1,2).
\end{equation}
For each $i$, let $F_i$ denote the zero family in \eqref{eq:zeros} from
block $i$ with $\rho=p^{-1}$. All factors of block $i$ remain in $\nu_k$
for $k=3-i$. Since $r_i\mid N_i$, we obtain
\begin{equation}\label{eq:families}
R_i\subseteq F_i\subseteq Z_k\quad(i\in\{1,2\},\ k=3-i).
\end{equation}

\begin{proposition}\label{prop:separation}
Assume the hypotheses of Lemma~\ref{lem:primes}. If $E_\Lambda$ is
orthogonal in $L^2(\mu_{p^{-1},D})$, then at least one $i\in\{1,2\}$
satisfies $\Lambda\cap(R_i\setminus Z_i)=\varnothing$.
\end{proposition}

\begin{proof}
Suppose that both intersections are nonempty. For $i=1,2$, take
$\lambda_i\in\Lambda\cap(R_i\setminus Z_i)$. Write
$\lambda_i=p^{d_i+1}a_i/(m_iN_i)$, where $a_i\in\Z$ and $r_i\nmid a_i$.
By \eqref{eq:families}, $\lambda_2\in Z_1$ while $\lambda_1\notin Z_1$.
Hence $\lambda_1\ne\lambda_2$. By \eqref{2.3} and \eqref{eq:zeros},
$\lambda_1-\lambda_2\in F_1\cup F_2$. Each $F_i$ is symmetric, so
there is an $i$ such that $\lambda_i-\lambda_k\in F_i$ for $k=3-i$.
Write $\lambda_i-\lambda_k=p^j b/(m_iN_i)$ with $j\ge1$ and
$b\in\Z\setminus N_i\Z$. Subtracting the difference from $\lambda_i$ gives
\[
\lambda_k=\frac{p^{d_i+1}a_i-p^j b}{m_iN_i}.
\]
If $j<d_i+1$, then after factoring out $p^j$, the remaining numerator
is congruent to $-b$ modulo $N_i$. If $j>d_i+1$, then after factoring out
$p^{d_i+1}$, it is congruent to $a_i$ modulo $N_i$. Both congruences
use $N_i\mid p$. In either case the remaining numerator is nonzero modulo
$N_i$, so $\lambda_k\in F_i\subseteq Z_k$. This contradicts the choice
of $\lambda_k$.

\medskip
Therefore $j=d_i+1$. Since $\lambda_k\notin F_i$, the numerator $a_i-b$
is divisible by $N_i$. Write $a_i-b=N_i z$, where $z\in\Z\setminus\{0\}$
because $\lambda_k\ne0$. The identity
$p^{d_k+1}a_k/(m_kN_k)=p^{d_i+1}z/m_i$ yields
$p^{d_k}a_k m_i=p^{d_i}z m_kN_k$. Since $r_k\nmid a_k$, taking
$r_k$-adic valuations gives
\[
d_k v_{r_k}(p)+v_{r_k}(m_i)
=d_i v_{r_k}(p)+v_{r_k}(m_kN_k)+v_{r_k}(z)
\ge d_i v_{r_k}(p)+v_{r_k}(m_kN_k).
\]
This contradicts \eqref{eq:prime-separation} for the prime $r_k$.
\end{proof}

\begin{proposition}\label{prop:necessarycriterion}
If $\mu_{p^{-1},D}$ is spectral, then \eqref{eq:criterion} holds.
\end{proposition}

\begin{proof}
Suppose that \eqref{eq:criterion} fails and take a spectrum $\Lambda$
containing $0$. By Proposition~\ref{prop:separation}, there is an $i$
with $\Lambda\cap(R_i\setminus Z_i)=\varnothing$. By \eqref{2.3} and
\eqref{eq:union}, we have $\Lambda\setminus\{0\}\subseteq R_i\cup Z_i$.
It follows that $\Lambda\setminus\{0\}\subseteq Z_i=\cZ(\widehat\nu_i)$.
Since $\eta_i$ has $r_i\ge2$ atoms, Lemma~\ref{lem:obstruction} excludes
$\Lambda$ as a spectrum of $\eta_i*\nu_i=\mu_{p^{-1},D}$.
\end{proof}

\begin{lemma}\label{lem:productdiv}
If $N_1\mid p$, $N_2\mid p$ and \eqref{eq:criterion} holds, then
$N_1N_2\mid p$.
\end{lemma}

\begin{proof}
By symmetry, assume $N_1\mid\widetilde m_2$. For every prime $L\mid N_2$,
\eqref{eq:cancellation-bound} gives
$v_L(N_1N_2)\le v_L(\widetilde m_2N_2)\le v_L(p)$.
For every prime $L\mid N_1$ with $L\nmid N_2$, the same bound follows
from $N_1\mid p$. Thus $N_1N_2\mid p$.
\end{proof}

\begin{proof}[Proof of necessity in Theorem~\ref{thm:main}]
By Proposition~\ref{prop:individual}, $p$ is an integer divisible by
$N_1$ and $N_2$. Proposition~\ref{prop:necessarycriterion} establishes
\eqref{eq:criterion}. Lemma~\ref{lem:productdiv} then gives $N_1N_2\mid p$.
\end{proof}

\medskip
To prove sufficiency in Theorem~\ref{thm:main}, we use
\eqref{eq:criterion} to move one digit block forward by a finite
number of levels. The resulting measure is the convolution of a
finite discrete measure and a measure generated by a Hadamard
triple. We first record the finite-level spectrum of a Hadamard
triple to apply it to the discrete factor.

\begin{lemma}\label{lem:be-hadamard-levels}
Let $(p,B,L)$ be an integer Hadamard triple and write $r=\#B$.
For $n\ge1$, let $B_n=\sum_{j=0}^{n-1}p^jB$ and
$L_n=\sum_{j=0}^{n-1}p^jL$. Write
$\nu_n=\bigast_{j=1}^n\delta_{p^{-j}B}$.
Each of $B_n$ and $L_n$ has $r^n$ elements with distinct residues
modulo $p^n$. The measure $\nu_n$ is $\delta_{p^{-n}B_n}$ and has
spectrum $L_n$. In particular, $\widehat{\nu_n}$ is $p^n$-periodic.
For $\nu=\mu_{p^{-1},B}$, we have
$\widehat{\nu}(\xi)=\widehat{\nu_n}(\xi)\widehat{\nu}(p^{-n}\xi)$.
For $n=0$, these statements hold with $B_0=L_0=\{0\}$ and
$\nu_0=\delta_0$.
\end{lemma}

\begin{proof}
If two digits in $B$ are congruent modulo $p$, then the Hadamard
matrix has two equal rows. Since the matrix is unitary, the digits
have distinct residues. The same argument for columns applies to
$L$. To compare two expansions over $B$ modulo $p^n$, reduce first
modulo $p$. The first digits agree. Subtract them, divide by $p$ and
repeat modulo $p^{n-1}$. This proves uniqueness of all the digits
from the residue modulo $p^n$. The argument over $L$ is identical.
Consequently, $\#B_n=\#L_n=r^n$. In the convolution defining $\nu_n$,
each word has mass $r^{-n}$ and gives a distinct point of
$p^{-n}B_n$. Hence $\nu_n=\delta_{p^{-n}B_n}$, which also proves
the asserted periodicity.

\medskip
Take distinct $\lambda,\lambda'\in L_n$. If their first different
digits occur at index $j$, counted from $0$, then
$\lambda-\lambda'=p^j(\ell-\ell'+pk)$ for
$\ell,\ell'\in L$ with $\ell\ne\ell'$ and $k\in\Z$.
The $(j+1)$-st factor of $\widehat{\nu_n}(\lambda-\lambda')$
is $m_B((\ell-\ell')/p+k)=0$ by the Hadamard property and the
$1$-periodicity of $m_B$. Thus $L_n$ gives $r^n$ orthonormal
exponentials in the $r^n$-dimensional space $L^2(\nu_n)$.
The identity for $\widehat\nu$ follows by splitting its convolution
at level $n$.
\end{proof}

\begin{proposition}\label{prop:sufficient}
Assume \eqref{eq:digits} and \eqref{eq:normalization}. Let $p\ge2$
be an integer with $N_1\mid p$ and $N_2\mid p$. If
$N_1\mid\widetilde m_2$, write $M=\widetilde m_2$,
$Q=\widetilde p_2$ and $c=m_1Q$, with the reduced coefficients from
\eqref{eq:reduced}. Then
\begin{equation}\label{eq:be-decomposition}
\mu_{p^{-1},QD}=\delta_A*\nu,
\end{equation}
where $A=M\sum_{j=0}^{d-1}p^jD_{N_2}$ and $\nu=\mu_{p^{-1},B}$
for $B=MD_{N_2}\oplus cD_{N_1}$.
We have $\#B=q$, $0\in B$ and $\gcd(B-B)=1$. There exists
$0\in L\subset\{0,\ldots,p-1\}$ such that $(p,B,L)$ is a Hadamard
triple. The measure $\delta_A$ has spectrum
\begin{equation}\label{eq:be-finite-spectrum}
F=\left\{\sum_{j=0}^{d-1}\frac{a_j}{Mp^jN_2}:
a_j\in D_{N_2}\right\}.
\end{equation}
If $d=0$, then $A=F=\{0\}$. For any integer spectrum $\Gamma$ of
$\nu$, the family $Q(F+\Gamma)$ is a spectrum of
$\mu_{p^{-1},D}$. In particular, \eqref{eq:criterion} implies
spectrality.
\end{proposition}

\begin{proof}
The identities $m_2Q=p^dM$ and $\gcd(M,Q)=1$ follow from
\eqref{eq:reduced}. Since $M\mid m_2$ and $\gcd(m_1,m_2)=1$, we
have $\gcd(M,c)=1$. Hence $\gcd(N_1,c)=1$ by $N_1\mid M$. If
$Ma+cb=Ma'+cb'$ for $a,a'\in D_{N_2}$ and $b,b'\in D_{N_1}$, then
$N_1\mid c(b-b')$. Thus $N_1\mid b-b'$. Since $|b-b'|<N_1$, we
obtain $b=b'$ and then $a=a'$. This proves that $B$ is a direct
sum with $\#B=q$. Since $0,M,c\in B$, it also gives $\gcd(B-B)=1$.

\medskip
The second digit block of $QD$ contributes $\delta_{p^{d-j}MD_{N_2}}$
at level $j\ge1$. Its first $d$ factors are therefore
$\delta_{p^jMD_{N_2}}$ for $0\le j<d$. The remaining factors
contribute $\delta_{p^{-j}MD_{N_2}}$ for $j\ge1$. This regrouping
is valid by absolute convergence of the random series in
Section~\ref{se2}. The first digit block contributes
$\delta_{p^{-j}cD_{N_1}}$ for $j\ge1$. These factors combine with
the tail of the second block to give $\nu$, since the sum defining
$B$ is direct. The triple $(p,D_{N_2},(p/N_2)D_{N_2})$ is
Hadamard, since the corresponding matrix is the normalized
$N_2$-point Fourier matrix. The first $d$ factors of the second
block form the $Mp^d$-dilation of the finite convolution in
Lemma~\ref{lem:be-hadamard-levels} for $D_{N_2}$. The dilated
measure is $\delta_A$ and has spectrum
\[
\frac{1}{Mp^d}\sum_{j=0}^{d-1}p^j\frac{p}{N_2} D_{N_2}
=\sum_{j=0}^{d-1}\frac{1}{Mp^jN_2}D_{N_2}=F.
\]

\medskip
To construct $L$, write $M=uM_0$, where $u$
contains exactly the prime powers in $M$ whose primes divide $N_2$.
Then $\gcd(M_0,N_2)=1$ and $uN_2\mid p$ by
\eqref{eq:cancellation-bound}. Choose the integers
of the form $p(a/(uN_2)+b/N_1)$ for $a\in D_{N_2}$ and
$b\in D_{N_1}$. These are integers since $uN_2\mid p$ and
$N_1\mid p$. For two different pairs $(a,b)$ and $(a',b')$, write
$\xi=(a-a')/(uN_2)+(b-b')/N_1$. If $a\ne a'$, then
\[
M\xi=\frac{M_0(a-a')}{N_2}+\frac{M(b-b')}{N_1}
\in \frac{\Z\setminus N_2\Z}{N_2},
\]
since $\gcd(M_0,N_2)=1$ and $N_1\mid M$. If $a=a'$, then
$b\ne b'$ and $c\xi=c(b-b')/N_1\in
(\Z\setminus N_1\Z)/N_1$ because $\gcd(c,N_1)=1$.
The corresponding block mask vanishes in each case, so $m_B(\xi)=0$.
In particular, $\xi$ cannot be an integer since $m_B$ equals $1$ on
$\Z$. Hence the chosen integers have distinct residues modulo $p$.
Taking the representatives in
$\{0,\ldots,p-1\}$ gives $L$. The zero relations persist by
$1$-periodicity of $m_B$. Hence $(p,B,L)$ is a Hadamard triple
and $0\in L$.

\medskip
By Theorem~\ref{thm:intspectrum}, $\nu$ has a spectrum in $\Z$.
For any such spectrum $\Gamma$, the inclusion $A\subset\Z$ allows
us to apply Lemma~\ref{lem:combine}. It follows that $F+\Gamma$ is
a spectrum of $\mu_{p^{-1},QD}$. Scaling from $QD$ to $D$ gives
the spectrum $Q(F+\Gamma)$ of $\mu_{p^{-1},D}$. If the second
alternative of \eqref{eq:criterion} holds, we interchange the
two digit blocks. This proves sufficiency in Theorem~\ref{thm:main}.
\end{proof}

\subsection{Tiling}

For the tiling result, we assume \eqref{eq:digits}, \eqref{eq:normalization}
and $p=q$. We use the integer Fourier criterion in
Theorem~\ref{thm:tilecriterion}.

\begin{proposition}\label{prop:tilenec}
If $T(p^{-1},D)$ is a translation tile, then \eqref{eq:criterion}
holds.
\end{proposition}

\begin{proof}
Since $D\subset\Z$ and $\#D=p$, Theorem~\ref{thm:tilecriterion}
gives
\begin{equation}\label{eq:integerzeros}
\Z\setminus\{0\}\subseteq\cZ(\widehat\mu_{p^{-1},D}).
\end{equation}
By \eqref{eq:integerzeros} and \eqref{eq:zeros}, there exist
$i\in\{1,2\}$, $k\ge1$ and $a\in\Z\setminus N_i\Z$ with
$m_iN_i=p^ka$. Since $p=N_1N_2$, we obtain $N_{3-i}\mid m_i$.
After interchanging the blocks if necessary, we
assume $N_1\mid m_2$. The result follows when $d=0$, since
$\widetilde m_2=m_2$.

\medskip
Assume $d\ge1$. Choose a prime $\ell\mid N_2$ attaining the
maximum in \eqref{eq:d}. Write $\alpha=v_\ell(N_2)$,
$\beta=v_\ell(N_1)$, $\tau=v_\ell(m_2)$ and
$h=v_\ell(p)=\alpha+\beta$. Then
$\tau+\alpha-1=dh+u$ for some $0\le u<h$. Thus
$\tau\ge h-\alpha+1=\beta+1$ and $v_\ell(m_1)=0$ by
\eqref{eq:normalization}. For $Q=\widetilde p_2$, we have
\[
v_\ell(Q)=\max\{dh-\tau,0\}=\max\{\alpha-1-u,0\}<\alpha.
\]
It follows that $v_\ell(m_1N_1Q)<h$. If $Q$ belonged to the
first block of zeros in \eqref{eq:zeros}, then $p$ would divide
$m_1N_1Q$, a contradiction. Since $Q$ is a positive integer,
\eqref{eq:integerzeros} shows that it belongs to the second block.
Hence $p^kb=m_2N_2Q=p^d\widetilde m_2N_2$ for some $k\ge1$ and
$b\in\Z\setminus N_2\Z$. If $k\le d$, then $N_2\mid b$, which
is impossible. For $k\ge d+1$, we obtain
$\widetilde m_2=N_1^{k-d}N_2^{k-d-1}b$. Thus
$N_1\mid\widetilde m_2$.
\end{proof}

\begin{proposition}\label{prop:tilesuff}
If \eqref{eq:criterion} holds, then $T(p^{-1},D)$ is a translational
tile.
\end{proposition}

\begin{proof}
After interchanging the blocks if necessary, assume
$N_1\mid\widetilde m_2$. Apply Proposition~\ref{prop:sufficient}
to obtain \eqref{eq:be-decomposition} and the Hadamard triple
$(p,B,L)$. By Lemma~\ref{lem:be-hadamard-levels} at level $1$,
$B$ has distinct residues modulo $p$. Since $\#B=p$, every residue
occurs once. For any nonzero integer $k$, choose the largest
$j\ge1$ such that $p^{j-1}\mid k$ and write $k=p^{j-1}a$.
Then $p\nmid a$ and
\[
m_B(p^{-j}k)=\frac{1}{p}\sum_{b=0}^{p-1}e^{2\pi iba/p}=0.
\]
Thus $\widehat\nu(k)=0$ and \eqref{eq:be-decomposition} gives
$\widehat\mu_{p^{-1},QD}(k)=0$. Since $QD\subset\Z$ and
$\#(QD)=p$, Theorem~\ref{thm:tilecriterion} implies that
$T(p^{-1},QD)$ is a translation tile. We have
$T(p^{-1},QD)=Q\,T(p^{-1},D)$, so scaling the tiling by $Q^{-1}$
proves the assertion.
\end{proof}

\begin{proof}[Proof of Theorem~\ref{thm:tilemain}]
Propositions~\ref{prop:tilenec} and~\ref{prop:tilesuff} give the
equivalence between tiling and \eqref{eq:criterion}. Since
$p=N_1N_2$, Theorem~\ref{thm:main} gives the equivalence between
\eqref{eq:criterion} and spectrality.
\end{proof}

\begin{lemma}\label{lem:tile-lebesgue}
Suppose that $p=\#D$ and write $T=T(p^{-1},D)$. If $|T|>0$, then
$\mu_{p^{-1},D}=|T|^{-1}\mathbf 1_T\,dx$.
\end{lemma}

\begin{proof}
Each image $\phi_a(T)$ has measure $|T|/p$. Since there are $p$
images and their union is $T$, their indicators sum to $\mathbf 1_T$
almost everywhere. Write $\sigma=|T|^{-1}\mathbf 1_T\,dx$.
For a Borel subset $E$ of $\R$, a change of variables gives
\[
\frac1p\sum_{a\in D}\sigma(\phi_a^{-1}(E))
=\frac1{|T|}\sum_{a\in D}|E\cap\phi_a(T)|
=\frac{|E\cap T|}{|T|}=\sigma(E).
\]
The uniqueness of the invariant probability measure gives
$\mu_{p^{-1},D}=\sigma$.
\end{proof}

\section{Beurling dimensions}\label{sec:beurling}

For a nonempty locally finite $\Lambda\subset\R$ and $t>0$, define
\begin{equation}\label{eq:be-density}
D_t^+(\Lambda)=\limsup_{R\to\infty}\frac{M_\Lambda(R)}{R^t}.
\end{equation}
If $\Lambda$ is an orthogonal set for a compactly supported probability
measure $\sigma$, then \eqref{2.3} gives
$(\Lambda-\Lambda)\setminus\{0\}\subseteq\cZ(\widehat\sigma)$.
Since $\widehat\sigma$ is
continuous and $\widehat\sigma(0)=1$, choose $\varepsilon>0$ with
$\widehat\sigma(u)\ne0$ for $|u|<\varepsilon$. Thus any two distinct
elements of $\Lambda$ are at distance at least $\varepsilon$.
In particular, $\Lambda$ is uniformly discrete and locally finite.

\subsection{Dimension bounds}

\begin{proposition}\label{prop:be-upper}
Let $p>1$ and let $D\subset\R$ be finite with $r=\#D\ge2$.
Write $s_D=\log r/\log p$. Every orthogonal set $\Lambda$ for
$\mu_{p^{-1},D}$ satisfies the estimate
\begin{equation}\label{eq:be-count}
M_\Lambda(R)\le CR^{s_D}\qquad(R\ge1).
\end{equation}
with a constant $C>0$ depending only on $p$ and $D$.
If $\Lambda$ is nonempty, then $D_{s_D}^+(\Lambda)<\infty$ and
$\dim_{\mathrm{Be}}\Lambda\le s_D$.
\end{proposition}

\begin{proof}
Let $\mu=\mu_{p^{-1},D}$, $T=\supp\mu$ and $H=\operatorname{diam}T$.
For $a\in D$, write $\phi_a(y)=(y+a)/p$. If $T$ contained only a
point $y$, then $\phi_a(y)$ and $\phi_b(y)$ for distinct $a,b\in D$
would be distinct points of $T$. Hence $H>0$. For a word
$w=(a_1,\ldots,a_n)$ with digits in $D$, let
$\phi_w=\phi_{a_1}\circ\cdots\circ\phi_{a_n}$. Let $D^0$ contain only
the empty word with $\phi_w$ the identity. Iteration of
$\mu=r^{-1}\sum_{a\in D}(\phi_a)_\#\mu$ gives
\[
\mu=r^{-n}\sum_{w\in D^n}(\phi_w)_\#\mu \quad(n\ge0).
\]
Since $(\phi_w)_\#\mu(\phi_w(T))=1$, the term indexed by $w$ in the
sum gives $\mu(\phi_w(T))\ge r^{-n}$. Since $\phi_w$ is a
composition of $n$ functions of contraction ratio $p^{-1}$,
$\operatorname{diam}\phi_w(T)=Hp^{-n}$.

\medskip
Fix $R\ge1$ and let $n\ge0$ be the least integer satisfying
$Hp^{-n}\le(6R)^{-1}$. Choose $w\in D^n$ and let $E=\phi_w(T)$.
For $x\in\R$, let $f_x=e_x\mathbf 1_E$ and choose $y_0\in E$. If
$\lambda\in\Lambda\cap[x-R,x+R]$ and $y\in E$, then
$2\pi |(x-\lambda)(y-y_0)|\le 2\pi R\,Hp^{-n}\le\pi/3$. Therefore
\[
\begin{aligned}
|\langle f_x,e_\lambda\rangle_{L^2(\mu)}|
&=\left|\int_E e^{2\pi i(x-\lambda)(y-y_0)}\,d\mu(y)\right|\\
&\ge\int_E\cos\bigl(2\pi(x-\lambda)(y-y_0)\bigr)\,d\mu(y)
\ge\tfrac12\mu(E).
\end{aligned}
\]
The exponentials have norm one in $L^2(\mu)$ because $\mu$ is a
probability measure. Bessel's inequality gives
\[
\#(\Lambda\cap[x-R,x+R])\,\frac{\mu(E)^2}{4}
\le\|f_x\|_{L^2(\mu)}^2=\mu(E).
\]
After division by $\mu(E)^2/4$ and taking the supremum over $x$, the
bound $\mu(E)\ge r^{-n}$ gives $M_\Lambda(R)\le 4r^n$.
If $n\ge1$, then the choice of $n$ gives $Hp^{-(n-1)}>(6R)^{-1}$.
Hence $r^n=p^{ns_D}<(6pHR)^{s_D}$. If $n=0$, then $r^n=1$.
The two bounds give \eqref{eq:be-count} with
$C=4\max\{1,(6pH)^{s_D}\}$. If $\Lambda$ is nonempty, then
$D_{s_D}^+(\Lambda)\le C$. For $t>s_D$, the bound
$M_\Lambda(R)/R^t\le CR^{s_D-t}$ gives $D_t^+(\Lambda)=0$.
The definition \eqref{eq:be-definition} yields
$\dim_{\mathrm{Be}}\Lambda\le s_D$.
\end{proof}

\begin{proposition}\label{prop:be-tile}
Let $D$ satisfy \eqref{eq:digits} and \eqref{eq:normalization} with
$p=N_1N_2$. If $\mu_{p^{-1},D}$ is spectral, then every spectrum
$\Lambda$ has $\dim_{\mathrm{Be}}\Lambda=1$.
\end{proposition}

\begin{proof}
By Theorem~\ref{thm:tilemain}, $T=T(p^{-1},D)$ is a translation
tile with $0<|T|<\infty$. Lemma~\ref{lem:tile-lebesgue} gives
$\mu_{p^{-1},D}=|T|^{-1}\mathbf 1_T\,dx$. Thus a spectrum $\Lambda$
of $\mu_{p^{-1},D}$ gives the orthonormal basis
$\{|T|^{-1/2} e_\lambda:\lambda\in\Lambda\}$ in $L^2(T,dx)$.
Indeed, multiplication by $|T|^{-1/2}$ is a surjective isometry
from $L^2(\mu_{p^{-1},D})$ onto $L^2(T,dx)$.

\medskip
For $g\in L^2(T,dx)$, extend $g$ by zero to $\R$ and let
$f(x)=\int_Tg(\xi)e^{-2\pi i x\xi}\,d\xi$. The integral exists by
Cauchy--Schwarz and $|T|<\infty$. By Fourier inversion in $L^2(\R)$,
the integral gives the continuous representatives of all $L^2(\R)$
functions with Fourier transform supported in $T$ under the
positive-sign convention. The basis
coefficient of $g$ at $\lambda$ equals $|T|^{-1/2}f(\lambda)$.
By Parseval's identity and Plancherel's theorem,
\[
\sum_{\lambda\in\Lambda}|f(\lambda)|^2
=|T|\,\|g\|_{L^2(T,dx)}^2
=|T|\,\|f\|_{L^2(\R)}^2.
\]
The equality gives the sampling bounds for Fourier support in $T$.
Landau's density theorem \cite[Theorem~3]{Landau67} gives
\[
\liminf_{R\to\infty}\inf_{x\in\R}
\frac{\#(\Lambda\cap[x-R,x+R])}{2R}\ge |T|.
\]
The density bound $|T|$ uses the $2\pi$ convention in the definition
of $f$. Since $|T|>0$, for all sufficiently large $R$,
$\#(\Lambda\cap[x-R,x+R])/(2R)\ge |T|/2$ for every $x\in\R$.
Hence $M_\Lambda(R)\ge |T|R$ for all sufficiently large $R$ and
$D_t^+(\Lambda)=\infty$
for $0<t<1$, giving $\dim_{\mathrm{Be}}\Lambda\ge1$.
Proposition~\ref{prop:be-upper} gives the reverse inequality
because $\#D=p$.
\end{proof}

\subsection{Transfer of spectra}

Proposition~\ref{prop:sufficient} transfers integer spectra of the
Hadamard measure in \eqref{eq:be-decomposition} to spectra of
$\mu_{p^{-1},D}$. Lemma~\ref{lem:be-finite} controls upper Beurling
densities under finite unions of translates and dilation.

\begin{lemma}\label{lem:be-finite}
Let $\Gamma\subset\R$ be nonempty and uniformly discrete and let
$F\subset\R$ be nonempty and finite. If $a\in\R\setminus\{0\}$,
then for every $t>0$,
\begin{equation}\label{eq:be-density-transfer}
|a|^{-t}D_t^+(\Gamma)
\le D_t^+\bigl(a(F+\Gamma)\bigr)
\le |a|^{-t}\#F\,D_t^+(\Gamma).
\end{equation}
In particular, $\dim_{\mathrm{Be}}(a(F+\Gamma))=\dim_{\mathrm{Be}}\Gamma$.
\end{lemma}

\begin{proof}
The finite union $F+\Gamma=\bigcup_{f\in F}(f+\Gamma)$ is locally
finite, since each translate $f+\Gamma$ is locally finite. Translation
preserves interval lengths and ranges over all centers in $\R$, so
$M_{f+\Gamma}(R)=M_\Gamma(R)$ for every $f\in F$. Counting one translate
gives the lower bound and summing the counts over all translates
gives the upper bound
\[
M_\Gamma(R)\le M_{F+\Gamma}(R)\le\#F\,M_\Gamma(R).
\]
The inverse dilation takes an interval with center $x$ and radius
$R$ to an interval with center $x/a$ and radius $R/|a|$.
Thus $M_{a(F+\Gamma)}(R)=M_{F+\Gamma}(R/|a|)$. Dividing the
counting bounds at radius $R/|a|$ by $R^t$ and taking upper limits
proves \eqref{eq:be-density-transfer}. In particular, the two
densities in \eqref{eq:be-density-transfer} vanish for exactly the
same exponents $t>0$. Taking the infima in
\eqref{eq:be-definition} proves the dimension identity.
\end{proof}

\begin{proposition}\label{prop:be-transfer}
With $Q,\nu,F$ as in Proposition~\ref{prop:sufficient}, let
$\Gamma\subset\Z$ be a spectrum of $\nu$. Then $Q(F+\Gamma)$ is
a spectrum of $\mu_{p^{-1},D}$ and
$\dim_{\mathrm{Be}}(Q(F+\Gamma))=\dim_{\mathrm{Be}}\Gamma$.
Distinct integer spectra of $\nu$ give distinct spectra of
$\mu_{p^{-1},D}$ under the transfer. Every spectrum produced by
the transfer is contained in $Q(F+\Z)$.
\end{proposition}

\begin{proof}
Proposition~\ref{prop:sufficient} gives spectrality of
$Q(F+\Gamma)$ for $\mu_{p^{-1},D}$. Lemma~\ref{lem:be-finite}
gives the dimension identity with $a=Q$. By
\eqref{eq:be-finite-spectrum}, $0\in F$. If $f\in
F\cap\Z$, then $e_f=e_0$ on $A\subset\Z$. Since $F$ is a
spectrum of $\delta_A$, equality of the exponentials implies $f=0$.
For $\Gamma\subset\Z$, a sum $f+\gamma$ is an integer only when
$f\in F\cap\Z=\{0\}$. Hence $(F+\Gamma)\cap\Z=\Gamma$. If
$Q(F+\Gamma)=Q(F+\Gamma')$, then division by $Q>0$ and
intersection with $\Z$ give $\Gamma=\Gamma'$. Finally,
$F+\Gamma\subset F+\Z$ because $\Gamma\subset\Z$.
\end{proof}

Proposition~\ref{prop:be-transfer} also gives a spectrum of maximal
dimension once an integer spectrum of the Hadamard measure has
positive upper density at the critical exponent $s$.

\begin{theorem}\label{thm:be-endpoints}
Let $D$ satisfy \eqref{eq:digits} and \eqref{eq:normalization}.
If $\mu_{p^{-1},D}$ is spectral, then $\mu_{p^{-1},D}$ has a
spectrum $\Lambda_{\max}$ with $0<D_s^+(\Lambda_{\max})<\infty$
and $\dim_{\mathrm{Be}}\Lambda_{\max}=s$.
\end{theorem}

\begin{proof}
By Theorem~\ref{thm:main}, $p$ is an integer multiple of $q$ and
\eqref{eq:criterion} holds. Interchange the digit blocks if
necessary and assume $N_1\mid\widetilde m_2$. Take the decomposition
$\mu_{p^{-1},QD}=\delta_A*\nu$ from Proposition~\ref{prop:sufficient},
with $\nu=\mu_{p^{-1},B}$ and the integer Hadamard triple $(p,B,L)$.

\medskip
To obtain a spectrum containing $L_n$ for all $n$ in
Lemma~\ref{lem:be-hadamard-levels}, apply the cycle construction
of Dutkay and Lai \cite[Theorem~3.9]{DL17}. For $\ell\in L$, let
$\psi_\ell(x)=(x+\ell)/p$. Let $\mathcal C$ consist of all points
in finite cycles $x_0,\ldots,x_{k-1}$ satisfying
$x_{j+1}=\psi_{\ell_j}(x_j)$ and $|m_B(x_j)|=1$ for $0\le j<k$,
with $\ell_j\in L$ and $x_k=x_0$. The cycle construction gives the
spectrum
\begin{equation}\label{eq:be-cycle-spectrum}
\Gamma_*=\bigcup_{n\ge0}\ \bigcup_{x\in\mathcal C}(L_n-p^n x)
\end{equation}
of $\nu$. For $x\in\mathcal C$, the equality $|m_B(x)|=1$ in the
triangle inequality for the average of the numbers $e^{2\pi i bx}$,
$b\in B$, forces all numbers to have the same argument. Since $0\in B$,
the common value is $1$. Therefore $bx\in\Z$ for every $b\in B$.
Since $0\in B$ and $\gcd(B-B)=1$, there exist integers $u_b$ with
$\sum_{b\in B}u_b b=1$. Thus $x=\sum_{b\in B}u_b bx\in\Z$.
Since $p$ and the elements of $L_n$ are integers, \eqref{eq:be-cycle-spectrum}
gives $\Gamma_*\subset\Z$.

\medskip
The relations $0\in L$, $\psi_0(0)=0$ and $m_B(0)=1$ give
$0\in\mathcal C$. Hence $L_n\subset\Gamma_*$ for every $n\ge1$.
Lemma~\ref{lem:be-hadamard-levels} gives $\#L_n=q^n$. Since
$L\subset\{0,\ldots,p-1\}$, the definition of $L_n$ gives
$L_n\subset[0,\sum_{j=0}^{n-1}p^j(p-1)]=[0,p^n-1]$. Therefore
$M_{\Gamma_*}(p^n)\ge q^n=p^{ns}$. In particular,
$D_s^+(\Gamma_*)\ge1$. For $0<t<s$,
$M_{\Gamma_*}(p^n)/(p^n)^t\ge p^{n(s-t)}\to\infty$.
Proposition~\ref{prop:be-upper} applied to $\nu$ with $\#B=q$ gives
$D_s^+(\Gamma_*)<\infty$ and $\dim_{\mathrm{Be}}\Gamma_*\le s$.
The divergence at every $0<t<s$ gives
$\dim_{\mathrm{Be}}\Gamma_*\ge s$.

\medskip
Let $\Lambda_{\max}=Q(F+\Gamma_*)$. Proposition~\ref{prop:be-transfer}
gives a spectrum of $\mu_{p^{-1},D}$ with
$\dim_{\mathrm{Be}}\Lambda_{\max}=s$. Since $Q>0$ and $F$ is finite,
\eqref{eq:be-density-transfer} gives
\[
0<Q^{-s}D_s^+(\Gamma_*)\le D_s^+(\Lambda_{\max})
\le Q^{-s}\#F\,D_s^+(\Gamma_*)<\infty.
\]
\end{proof}

\subsection{Spectra of prescribed dimension}

Proposition~\ref{prop:be-transfer} requires integer spectra of the
Hadamard factor. Lu \cite[Theorem~1.3]{Lu26} studied prescribed
dimensions for Hadamard measures together with common spectral
multipliers. Lemma~\ref{lem:be-interpolation} constructs integer
spectra of prescribed dimension by controlling the number of residues
at every scale.

\medskip
Fix a one-dimensional integer Hadamard triple $(p,B,L)$ with
$q=\#B$ and $2\le q<p$. Write $\nu=\mu_{p^{-1},B}$ and use
$B_n$, $L_n$ and $\nu_n$ from Lemma~\ref{lem:be-hadamard-levels}.
To use base-$p$ digits, choose $\ell_0\in L$ and replace $L$ by the
representatives of $L-\ell_0$ in $\{0,1,\ldots,p-1\}$. Translation
by $-\ell_0$ multiplies row $b$ of the Hadamard matrix by
$e^{-2\pi i b\ell_0/p}$. Taking residues preserves each entry because
$B\subset\mathbb Z$. Thus $0\in L\subset\{0,1,\ldots,p-1\}$ may be
assumed throughout the construction.

\begin{lemma}\label{lem:ip-shifts}
There exist $K\in\mathbb N$ and $0<\varepsilon\le1/2$ with the
following properties.
\begin{enumerate}[\rm(i)]
\item For each $x\in[0,2]$, at least two distinct integers
$k\in\{1,\ldots,K\}$ satisfy $|\widehat\nu(x+k)|\ge\varepsilon$.
\item For each $x\in[0,2]$ and $H>0$, at least two distinct integers
$k>H$ satisfy $|\widehat\nu(x+k)|\ge\varepsilon^2$.
\end{enumerate}
\end{lemma}

\begin{proof}
The compact support of $\nu$ permits integration of the exponential
power series uniformly on compact subsets of $\mathbb C$. Thus
$\widehat\nu$ extends to an entire function. Since
$\widehat\nu(0)=1$, the zeros of $\widehat\nu$ in $[0,2]$ are finite. Let $Z_0$ be
the number of zeros in $[0,2]$ and choose $n\ge1$ with
$(p/q)^n>Z_0+2$.

\medskip
By Lemma~\ref{lem:be-hadamard-levels}, $\nu_n=\delta_{p^{-n}B_n}$
and $B_n$ has $q^n$ elements with distinct residues modulo $p^n$.
For every $x\in[0,2]$, character orthogonality gives
\begin{align*}
\sum_{k=0}^{p^n-1}|\widehat{\nu_n}(x+k)|^2
&=q^{-2n}\sum_{a,b\in B_n}e^{2\pi i(a-b)x/p^n}
   \sum_{k=0}^{p^n-1}e^{2\pi i(a-b)k/p^n}\\
&=(p/q)^n.
\end{align*}
The inner sum is $p^n$ when $a=b$ and is zero otherwise. Since
each squared modulus in the first sum is at most $1$, at least
$Z_0+3$ indices $k$ satisfy $\widehat{\nu_n}(x+k)\ne0$. The arguments
$(x+k)/p^n$ for $0\le k<p^n$ are distinct and belong to $[0,2]$.
At most $Z_0$ of the arguments are zeros of $\widehat\nu$.
The factorization in Lemma~\ref{lem:be-hadamard-levels} therefore
leaves at least three indices with $\widehat\nu(x+k)\ne0$.
At most one index equals $0$, so at least two indices are positive.

\medskip
For a bound independent of $x$, let $K=p^n-1$ and define
\[
G(x)=\max_{1\le a<b\le K}\min\{|\widehat\nu(x+a)|,|\widehat\nu(x+b)|\}.
\]
Since $G$ is continuous and positive on $[0,2]$, choose
$0<\varepsilon\le1/2$ with $G(x)\ge\varepsilon$ for all $x\in[0,2]$.
A pair attaining $G(x)$ proves (i).

\medskip
For (ii), fix $x\in[0,2]$ and take two distinct shifts $a_0,a_1$
from (i). Choose $J$ with $p^J>\max\{H,K+2\}$. For $i=0,1$, let
$z_i=(x+a_i)/p^J$. Since $0\le x+a_i\le K+2<p^J$, part (i)
applies at $z_i$ and yields an integer $h_i\in\{1,\ldots,K\}$
with $|\widehat\nu(z_i+h_i)|\ge\varepsilon$. Let $k_i=a_i+p^Jh_i$.
Both $k_i$ exceed $H$ and the residues $a_0,a_1$ modulo $p^J$ are
distinct. The $p^J$-periodicity and factorization in
Lemma~\ref{lem:be-hadamard-levels} give
\[
|\widehat\nu(x+k_i)|
=|\widehat{\nu_J}(x+a_i)|\,|\widehat\nu(z_i+h_i)|
\ge|\widehat\nu(x+a_i)|\,|\widehat\nu(z_i+h_i)|
\ge\varepsilon^2.
\]
The comparison of the moduli at $x+a_i$ follows from
$|\widehat\nu(x+a_i)|=|\widehat{\nu_J}(x+a_i)|\,|\widehat\nu(z_i)|$
and $|\widehat\nu(z_i)|\le1$.
\end{proof}

\begin{lemma}\label{lem:ip-completeness}
Let $0<n_1<n_2<\cdots$ and let $\Gamma_r$ be a spectrum of
$\nu_{n_r}$ for each $r\ge1$. Assume $\Gamma_r\subset\Gamma_{r+1}$
for all $r$ and, for some $c_*>0$,
$|\widehat\nu(p^{-n_r}\lambda)|\ge c_*$ whenever $\lambda\in\Gamma_r$.
Then $\Gamma=\bigcup_{r\ge1}\Gamma_r$ is a spectrum of $\nu$.
\end{lemma}

\begin{proof}
For distinct $\lambda,\lambda'\in\Gamma$, nesting gives an $r$
with $\lambda,\lambda'\in\Gamma_r$. Since $\Gamma_r$ is a spectrum,
$\widehat{\nu_{n_r}}(\lambda-\lambda')=0$. The factorization in
Lemma~\ref{lem:be-hadamard-levels} yields
$\widehat\nu(\lambda-\lambda')=0$. By \eqref{2.3} and
Theorem~\ref{2.15}(i), $Q_{\nu,\Gamma}(\xi)\le1$ for all
$\xi\in\mathbb R$.

\medskip
Fix $\xi\in\mathbb R$. The inequality
$|\widehat\nu(u+v)-\widehat\nu(u)|\le2\pi|v|\int|x|\,d\nu(x)$
follows from $|e^{2\pi i vx}-1|\le2\pi|vx|$.
Since $p^{-n_r}|\xi|\to0$, the bound
$|\widehat\nu(p^{-n_r}\lambda)|\ge c_*$ implies
$|\widehat\nu(p^{-n_r}(\xi+\lambda))|\ge c_*/2$ for all
$\lambda\in\Gamma_r$ when $r$ is large enough. For $\lambda\in\Gamma$,
define $f_r(\lambda)=\mathbf 1_{\Gamma_r}(\lambda)
|\widehat{\nu_{n_r}}(\xi+\lambda)|^2$. Lemma~\ref{lem:be-hadamard-levels}
then gives
\[
0\le f_r(\lambda)\le 4c_*^{-2}|\widehat\nu(\xi+\lambda)|^2.
\]
The right-hand side is summable over $\Gamma$ because
$Q_{\nu,\Gamma}(\xi)\le1$. For any fixed $u\in\mathbb R$,
$|\widehat{\nu_{n_r}}(u)-\widehat\nu(u)|
\le|1-\widehat\nu(p^{-n_r}u)|\to0$ by Lemma~\ref{lem:be-hadamard-levels}.
Each $\lambda\in\Gamma$ is in $\Gamma_r$ for all sufficiently large
$r$. Thus $f_r(\lambda)\to|\widehat\nu(\xi+\lambda)|^2$.
Parseval's identity for $\Gamma_r$ gives
$\sum_{\lambda\in\Gamma} f_r(\lambda)=1$. Dominated convergence for
counting measure on $\Gamma$ yields $Q_{\nu,\Gamma}(\xi)=1$.
Since $\xi$ was arbitrary, Theorem~\ref{2.15}(ii) proves completeness.
\end{proof}

\begin{lemma}\label{lem:be-interpolation}
Let $(p,B,L)$ be a one-dimensional integer Hadamard triple with
$2\le q=\#B<p$. For each $t\in[0,\log q/\log p]$, the measure
$\mu_{p^{-1},B}$ has continuum many distinct spectra
$\Gamma\subset\mathbb Z_{\ge0}$ with $0\in\Gamma$ and
$\dim_{\mathrm{Be}}\Gamma=t$.
\end{lemma}

\begin{proof}
Fix $t$ and write $\theta=t\log p/\log q$ and $b_j=\lfloor\theta j\rfloor$
for $j\ge0$. At stage $r$, extend each $a\in\Gamma_{r-1}$ by each
block $c\in L_{n_r-n_{r-1}}$. The block $c=0$ retains $a$. For $c\ne0$,
shift the extension by a positive multiple of $p^{n_r}$. Use bounded
shifts for the part $C_r$ controlling the dimension and large shifts
for the remaining part $S_r$. For $C_r$, allow every digit in $L$ at
position $j$ if $b_{j+1}-b_j=1$ and only $0$ otherwise. Since
$0\le\theta\le1$, the increments are $0$ or $1$.

\medskip
Let $K,\varepsilon$ be as in Lemma~\ref{lem:ip-shifts}. By continuity
at $0$, choose $0<\delta\le1$ with $|\widehat\nu(u)|\ge1/2$ for
$|u|\le\delta$. Start with $n_0=0$, $\Gamma_0=C_0=\{0\}$ and
$S_0=\varnothing$. At stage $r$, write $n=n_{r-1}$ and choose $m=n_r>n$
with $\max\Gamma_{r-1}<\delta p^m$ and $p^m>v_i$ for $1\le i<r$,
using the larger candidate $v_i$ from each earlier binary choice.
If $t>0$, also require $b_m>b_n$. For $h=m-n$, let $V_r\subset L_h$
consist of the blocks
$c=\sum_{j=n}^{m-1}p^{j-n}\ell_j$ with the prescribed digits.
Exactly $b_m-b_n$ positions admit all $q$ digits. By uniqueness of
the digit expansions in Lemma~\ref{lem:be-hadamard-levels},
$0\in V_r$ and $\#V_r=q^{b_m-b_n}$. For $a\in\Gamma_{r-1}$
and $c\in L_h$, define
\begin{equation}\label{eq:ip-extension}
\lambda(a,c)=a+p^nc+p^mk(a,c).
\end{equation}
Let $k(a,0)=0$. All values in \eqref{eq:ip-extension} form $\Gamma_r$.
Pairs in $C_{r-1}\times V_r$ give $C_r$ and the remaining pairs give
$S_r$. For example, take $p=4$, $L=\{0,1\}$ and $\theta=1/2$.
At $n=0$, $m=2$, only position $1$ admits $1$, so $V_1=\{0,4\}$
and $C_1=\{0,4+16k(0,4)\}$.

\medskip
For $c\ne0$, the bounds $a<\delta p^m$ and $c<p^h$
give $0\le(a+p^nc)/p^m<2$. At $(a+p^nc)/p^m$, apply
Lemma~\ref{lem:ip-shifts}(i) for $C_{r-1}\times V_r$ and
Lemma~\ref{lem:ip-shifts}(ii) for the remaining pairs. For a new
element of $S_r$, choose the shift large enough for $\lambda(a,c)$
to exceed twice the largest element already assigned to $S_r$ plus
$1$. Start with $S_{r-1}$ and use a maximum of $0$ when no element
has been assigned.

\medskip
Process $(0,c_r)$ first among pairs with $c\ne0$. Take the smallest
nonzero $c_r$ in $V_r$ if $t>0$ and in $L_h$ if $t=0$. Existence follows
from $\#V_r=q^{b_m-b_n}\ge q$ if $t>0$ and $\#L_h=q^h\ge q$ if $t=0$.
For each binary prefix of length $r-1$, fix $m$ and $c_r$.
Choose two admissible shifts $k_0<k_1$ for $(0,c_r)$
by Lemma~\ref{lem:ip-shifts} and write
\[
u_r=p^n c_r+p^m k_0,\qquad v_r=p^n c_r+p^m k_1.
\]
Use the $r$-th bit to choose between $u_r$ and $v_r$.
Make all remaining choices at this stage depend only on the first $r$ bits.

\medskip
\begin{samepage}
\noindent\textit{Claim 1.} The $\Gamma_r$ are nested spectra of
$\nu_{n_r}$ and $\Gamma=\bigcup_{r\ge0}\Gamma_r$ is a spectrum of
$\nu$.\par\nopagebreak[4]
\begin{proof}
The relation $\lambda(a,0)=a$ gives $\Gamma_{r-1}\subset\Gamma_r$.
The initial spectrum $\Gamma_0=\{0\}$ corresponds to $\nu_0=\delta_0$.
Assume $\Gamma_{r-1}$ is a spectrum of $\nu_n$ and write
$S_{p^{-n}}(x)=p^{-n}x$. Splitting the $m$ factors at level $n$ gives
$\nu_m=\delta_{p^{-n}B_n}*(S_{p^{-n}})_\#\nu_h$. By dilation,
$p^nL_h$ is a spectrum of $(S_{p^{-n}})_\#\nu_h$.
Since $(p^{-n}b)(p^nc)=bc\in\mathbb Z$ for $b\in B_n$ and $c\in L_h$,
Lemma~\ref{lem:combine} gives the spectrum $\Gamma_{r-1}+p^nL_h$
of $\nu_m$. Since $\dim L^2(\nu_m)=q^m$, the $q^nq^h=q^m$ pairs
give distinct sums. By \eqref{eq:ip-extension},
$e_{\lambda(a,c)}=e_{a+p^nc}$ on $p^{-m}B_m$. Consequently, $\Gamma_r$
is a spectrum of $\nu_m$ with unique pair representations.
For $c\ne0$, the shift bounds in Lemma~\ref{lem:ip-shifts} give
$|\widehat\nu(p^{-m}\lambda(a,c))|\ge\varepsilon^2$. For $c=0$,
$a/p^m<\delta$ gives $|\widehat\nu(p^{-m}a)|\ge1/2$.
Lemma~\ref{lem:ip-completeness} now gives the spectrum $\Gamma$.
\end{proof}
\end{samepage}

\medskip
\noindent\textit{Claim 2.} The spectrum $\Gamma$ has Beurling
dimension $t$.\par\nopagebreak[4]
\begin{proof}
Let $C=\bigcup_{r\ge0}C_r$ and $S=\bigcup_{r\ge0}S_r$. The pairs
$(a,0)$ give $C_{r-1}\subset C_r$ and $S_{r-1}\subset S_r$.
By uniqueness in Claim~1, $C\cap S=\varnothing$. Also $\Gamma=C\cup S$
and $\#C_r=\#C_{r-1}\#V_r=q^{b_m}$ by induction from $\#C_0=1$.
For $a\in C_{r-1}$ and $c\in V_r$, the bounds $a<p^m$,
$c<p^h$ and $0\le k(a,c)\le K$ give $C_r\subset[0,(K+2)p^m]$.
Thus $M_\Gamma(R_m)\ge q^{b_m}\ge p^{tm}/q$ at $R_m=(K+2)p^m$.
For $0<u<t$, the quotient $M_\Gamma(R_m)/R_m^u$ tends to infinity
along $m=n_r\to\infty$. Thus $\dim_{\mathrm{Be}}\Gamma\ge t$ by
\eqref{eq:be-definition}. For $t=0$, nonnegativity gives the bound.

\medskip
For $k\ge1$, take the stage with $n<k\le m$. For each $a\in C_{r-1}$,
the residue in \eqref{eq:ip-extension} modulo $p^k$ depends only on
$\ell_n,\ldots,\ell_{k-1}$. Thus $C_r$ has at most
$q^{b_n}q^{b_k-b_n}=q^{b_k}$ residue classes. At stages after $r$,
each increment in \eqref{eq:ip-extension} is divisible by $p^m$.
Hence $C$ has at most $q^{b_k}$ classes modulo $p^k$.
For $p^{k-1}\le2R<p^k$, an interval of length $2R$ meets each
class at most once, so $M_C(R)\le q^{b_k}\le p^{tk}\le(2pR)^t$.
If an interval of length $2R$ contains $J\ge1$ elements of $S$, the
largest is at least $2^{J-1}$ times the smallest by the gap condition.
The smallest is a positive integer, so $2^{J-1}-1\le2R$.
Consequently $M_\Gamma(R)\le(2pR)^t+1+\log_2(2R+1)$.
For every $u>t$, division by $R^u$ gives a bound tending to $0$.
Thus $\dim_{\mathrm{Be}}\Gamma\le t$.
\end{proof}

\medskip
\noindent\textit{Claim 3.} Different binary sequences give different
spectra.\par\nopagebreak[4]
\begin{proof}
The candidates $u_r,v_r$ agree modulo $p^{n_r}$ and define the same
exponential on $\operatorname{supp}\nu_{n_r}$. By orthogonality,
$\Gamma_r$ contains only the chosen candidate. Every new element at
stage $j>r$ is at least $p^{n_j}>v_r$ by \eqref{eq:ip-extension} and
the positive shift. The unchosen candidate never enters $\Gamma$.
For two sequences with the first differing bit at stage $r$, the
same pair $u_r,v_r$ supplies opposite choices. The two resulting
spectra therefore differ.
\end{proof}

The construction gives $2^{\aleph_0}$ distinct spectra in
$\mathbb Z_{\ge0}$ containing $0$.
\end{proof}

\begin{proof}[Proof of Theorem~\ref{thm:be-range}]
Let $\mu=\mu_{p^{-1},D}$ be as in Theorem~\ref{thm:be-range}.
If $p=q$, then Proposition~\ref{prop:be-tile} yields
$\mathcal B(\mu)=\{1\}$. Assume $p>q$. Proposition~\ref{prop:be-upper}
gives $\mathcal B(\mu)\subseteq[0,s]$.

\medskip
By Theorem~\ref{thm:main}, at least one condition in \eqref{eq:criterion}
holds. After interchanging the blocks if necessary, assume
$N_1\mid\widetilde m_2$. Proposition~\ref{prop:sufficient} gives
the decomposition $\mu_{p^{-1},QD}=\delta_A*\nu$ in
\eqref{eq:be-decomposition} and the finite spectrum $F$ in
\eqref{eq:be-finite-spectrum}. The factor $\nu=\mu_{p^{-1},B}$
comes from an integer Hadamard triple with $\#B=q<p$.

\medskip
Fix $t\in[0,s]$. Lemma~\ref{lem:be-interpolation} gives continuum
many distinct integer spectra $\Gamma$ of $\nu$ with Beurling
dimension $t$. By Proposition~\ref{prop:be-transfer}, the spectra
$Q(F+\Gamma)$ of $\mu$ have dimension $t$ and are distinct for
distinct $\Gamma$. All transferred spectra lie in the fixed
countable subset $Q(F+\mathbb Z)$ of $\mathbb R$. The countable subset
$Q(F+\mathbb Z)$ has at most continuum many subsets. The inclusion
$[0,s]\subseteq\mathcal B(\mu)$ completes
the proof of \eqref{eq:be-full-range}.
\end{proof}

\medskip






\begin{thebibliography}{99}
\bibitem{AL23}
L.-X. An and C.-K. Lai,
Product-form Hadamard triples and its spectral self-similar measures,
\emph{Adv. Math.} \textbf{431} (2023), Paper No.~109257.

\bibitem{AW21}
L.-X. An and C. Wang,
On self-similar spectral measures,
\emph{J. Funct. Anal.} \textbf{280} (2021), no.~3,
Paper No.~108821.

\bibitem{DHL14}
X.-R. Dai, X.-G. He and K.-S. Lau,
On spectral $N$-Bernoulli measures,
\emph{Adv. Math.} \textbf{259} (2014), 511--531.

\bibitem{DHL19}
D. E. Dutkay, J. Haussermann and C.-K. Lai,
Hadamard triples generate self-affine spectral measures,
\emph{Trans. Amer. Math. Soc.} \textbf{371} (2019), no.~2,
1439--1481.

\bibitem{DJ09}
D. E. Dutkay and P. E. T. Jorgensen,
Quasiperiodic spectra and orthogonality for iterated function system measures,
\emph{Math. Z.} \textbf{261} (2009), no.~2, 373--397.

\bibitem{DL17}
D. E. Dutkay and C.-K. Lai,
Spectral measures generated by arbitrary and random convolutions,
\emph{J. Math. Pures Appl.} \textbf{107} (2017), no.~2,
183--204.

\bibitem{Fug74}
B. Fuglede,
Commuting self-adjoint partial differential operators and a group
theoretic problem,
\emph{J. Funct. Anal.} \textbf{16} (1974), 101--121.

\bibitem{JP98}
P. E. T. Jorgensen and S. Pedersen,
Dense analytic subspaces in fractal $L^2$-spaces,
\emph{J. Anal. Math.} \textbf{75} (1998), 185--228.

\bibitem{Kenyon92}
R. Kenyon,
Self-replicating tilings,
in \emph{Symbolic Dynamics and Its Applications},
Contemp. Math. \textbf{135}, Amer. Math. Soc.,
Providence, RI, 1992, 239--263.

\bibitem{LW02}
I. \L{}aba and Y. Wang,
On spectral Cantor measures,
\emph{J. Funct. Anal.} \textbf{193} (2002), no.~2, 409--420.

\bibitem{LW96}
J. C. Lagarias and Y. Wang,
Self-affine tiles in $\mathbb R^n$,
\emph{Adv. Math.} \textbf{121} (1996), no.~1, 21--49.

\bibitem{LW96I}
J. C. Lagarias and Y. Wang,
Integral self-affine tiles in $\mathbb R^n$. I. Standard and nonstandard digit sets,
\emph{J. London Math. Soc.} (2) \textbf{54} (1996), no.~1, 161--179.

\bibitem{Landau67}
H. J. Landau,
Necessary density conditions for sampling and interpolation of
certain entire functions,
\emph{Acta Math.} \textbf{117} (1967), 37--52.

\bibitem{LZ26}
S.-J. Li and T. Zhou,
Common spectra with prescribed Beurling densities for product-form
Hadamard digit sets,
preprint, 2026, arXiv:2612.26259.

\bibitem{LPW19}
J.-C. Liu, R.-G. Peng and H.-H. Wu,
Spectral properties of self-similar measures with product-form
digit sets,
\emph{J. Math. Anal. Appl.} \textbf{473} (2019), no.~1, 479--489.

\bibitem{LWZ26}
J.-C. Liu, J.-J. Wang and J. Zheng,
Spectrality of product-form self-similar measures and tiles,
preprint, 2026, arXiv:2603.21031v2.

\bibitem{Lu26}
Z.-Y. Lu,
The spectral eigenvalue set and Beurling dimension on self-similar
measures,
\emph{J. Math. Pures Appl.} \textbf{205} (2026),
Paper No.~103809.

\bibitem{SWC22}
J. Su, S. Wu and M.-L. Chen,
Spectrality of self-similar measures with product-form digits,
\emph{Forum Math.} \textbf{34} (2022), no.~5, 1355--1364.

\bibitem{YW26}
X. Yang and W.-J. Wang,
Spectral eigenvalue set of self-similar measures associated with
product-form Hadamard triples,
preprint, 2026, arXiv:2607.15743.

\end{thebibliography}
\end{document}